\documentclass[11pt,a4paper]{amsart}
\usepackage[T1]{fontenc}
\IfFileExists{lmodern.sty}{\usepackage{lmodern}}{}
\usepackage[margin=1in]{geometry}
\usepackage{amsmath,amssymb,amsthm,mathtools}
\usepackage[expansion=false]{microtype}
\usepackage{enumitem}
\usepackage{booktabs}
\usepackage{hyperref}

\setlist[enumerate]{leftmargin=*,itemsep=2pt,topsep=4pt}

\newtheorem{theorem}{Theorem}[section]
\newtheorem{lemma}[theorem]{Lemma}
\newtheorem{proposition}[theorem]{Proposition}
\newtheorem{corollary}[theorem]{Corollary}
\newtheorem{mainthm}{Theorem}

\newtheorem{maincor}[mainthm]{Corollary}
\theoremstyle{definition}
\newtheorem{definition}[theorem]{Definition}
\newtheorem{example}[theorem]{Example}
\newtheorem{problem}[theorem]{Problem}
\theoremstyle{remark}
\newtheorem{remark}[theorem]{Remark}

\DeclareMathOperator{\srad}{srad}
\DeclareMathOperator{\rad}{rad}
\DeclareMathOperator{\spn}{span}
\DeclareMathOperator{\GL}{GL}
\newcommand{\cS}{\mathcal S}
\newcommand{\cT}{\mathcal T}
\newcommand{\cK}{\mathcal K}
\newcommand{\cW}{\mathcal W}
\newcommand{\cO}{\mathcal O}
\newcommand{\cP}{\mathfrak P}
\newcommand{\bbC}{\mathbb C}
\newcommand{\one}{\mathbf 1}
\newcommand{\jp}{\bullet}
\newcommand{\cp}{\mathbin{\circ}}
\newcommand{\Itr}{I_{\mathrm{tr}}}
\newcommand{\bcl}[1]{\overline{#1}}

\begin{document}

\title[Obstructions to discontinuous Jordan homomorphisms]{Tracial and hereditary obstructions to discontinuous dense-range Jordan homomorphisms into $C^*$-algebras}

\author{Ali Jabbari}
\address{Department of Applied Mathematics and Informatics,
Kyrgyz--Turkish Manas University, Bishkek, Kyrgyzstan}
\email{ali.jabbari@manas.edu.kg}


\begin{abstract}
Let $T\colon A\to B$ be a complex-linear Jordan homomorphism with dense range from a Banach algebra $A$ into a $C^*$-algebra $B$. We assume neither an involution on $A$, nor that $T$ preserves  adjoints, nor the existence of units. We prove that the separating space $\cS(T)$ is annihilated by the GNS representation of every tracial state of $B$. Combining this with the Civin--Yood  ideal theorem and a transfer argument through quotients, we show that $\cS(T)$ is a closed ideal of $B$ {every nonzero subquotient of which is projectionless and has no tracial state};  consequently no nonzero subquotient of $\cS(T)$ is of type~I. Hence $T$ is continuous whenever every nonzero closed ideal of $B$ has a nonzero subquotient that contains a nonzero projection or admits a tracial state. This single criterion contains the continuity criteria for targets of real rank zero, of type~I, residually finite-dimensional, or strongly semisimple, and it is  strictly stronger than requiring the tracial states of $B$ to be jointly faithful. We give applications to targets with discontinuous spectral radius and no nonzero idempotents, which lie  outside all the classical criteria. The Razak--Jacelon algebra $\cW$ and uncountable $c_0$-sums of copies of $\cW$ (which have no faithful tracial state) are already covered by the direct  tracial result. The cone $C_0((0,1],\cO_2\otimes\cK)$ has no tracial states at all and requires the hereditary criterion. We also record the characteristic-set description of $\cS(T)$  suggested by the recent work of Rosendal and Suarez. The stabilization $\cW\otimes\cK$ is a natural test case among the simple targets not covered by our results.
\end{abstract}

\maketitle

\section{Introduction}\label{sec:intro}

A homomorphism $T\colon A\to B$ of Banach algebras is \emph{automatically
continuous} if continuity follows from the algebraic structure alone.
Johnson's theorem~\cite{Johnson} gives continuity of every homomorphism of
a Banach algebra \emph{onto} a semisimple Banach algebra, and Rickart's
theorem gives continuity of every homomorphism with dense range into a
strongly semisimple one; see~\cite{Dales,Sinclair,Villena}. Whether every
homomorphism with \emph{dense range} into a semisimple Banach algebra is
continuous is a long-standing open question~\cite{Dales,Villena}. The
same questions arise for Jordan homomorphisms: Sinclair~\cite{SinclairJordan}
proved continuity of surjective Jordan homomorphisms onto semisimple
Banach algebras, and Civin and Yood~\cite{CivinYood} proved continuity of
dense-range Jordan homomorphisms into strongly semisimple algebras
\cite[Theorem~4.6]{CivinYood} and of surjective ones onto $C^*$-algebras
\cite[Theorem~5.8]{CivinYood}. Dense-range criteria under continuity of
the spectral radius were obtained in~\cite{GanesaMoorthySiva,BaloEtAl}; for
Jordan $*$-homomorphisms see~\cite[Theorem~5.4]{CivinYood}
and~\cite{Draghia}.

This paper concerns dense-range Jordan homomorphisms into
$C^*$-algebras. Throughout, $A$ is a complex Banach algebra and $B$ a
$C^*$-algebra, both possibly nonunital; $T\colon A\to B$ is complex-linear
with $T(a^2)=T(a)^2$; $A$ carries no involution and $T$ is not assumed to
be a $*$-map. The separating space
\[
\cS(T)=\{b\in B:\ \exists\, a_n\to 0 \text{ in } A \text{ with } T(a_n)\to b\}
\]
vanishes exactly when $T$ is continuous, and by Civin--Yood it is a closed
two-sided ideal of $B$ when $T$ has dense range (Corollary~\ref{cor:CY}).
Let $\cT(B)$ be the set of tracial states of $B$, let $\pi_\tau$ be the
GNS representation of $\tau\in\cT(B)$, and put
$\Itr(B)=\bigcap_{\tau\in\cT(B)}\ker\pi_\tau$. Our first result is a
tracial obstruction.

\begin{mainthm}[Theorem~\ref{thm:A}]\label{mainA}
If $T\colon A\to B$ is a dense-range Jordan homomorphism into a
$C^*$-algebra, then $\cS(T)\subseteq\Itr(B)$. In particular $T$ is
continuous if the tracial states of $B$ are jointly faithful.
\end{mainthm}

The proof uses only that $\cS(T)$ is a Jordan ideal and that tracial
states are bounded by the spectral radius; it does not need the
Civin--Yood ideal theorem. The second, and main, result exploits the fact
that the separating space behaves well under passing to quotients.

\begin{mainthm}[Theorem~\ref{thm:B}]\label{mainB}
Let $T\colon A\to B$ be a dense-range Jordan homomorphism into a
$C^*$-algebra and $J=\cS(T)$. If $K\subsetneq L\subseteq J$ are closed
ideals of $B$, then the $C^*$-algebra $L/K$ contains no nonzero
projection and admits no tracial state. Consequently $L/K$ is not of
type~I.
\end{mainthm}

The type~I conclusion is not an independent obstruction: a nonzero
type~I algebra always has a nonzero quotient containing a projection
(Lemma~\ref{lem:typeI}), so it follows from the hereditary form of the
projection statement. Writing $\cP$ for the class of nonzero
$C^*$-algebras that contain a nonzero projection or admit a tracial
state, we obtain a single continuity criterion.

\begin{maincor}[Corollary~\ref{cor:C}]\label{mainC}
If every nonzero closed ideal of the $C^*$-algebra $B$ has a nonzero
subquotient in $\cP$, then every dense-range Jordan homomorphism from a
Banach algebra into $B$ is continuous.
\end{maincor}

Equivalently (Proposition~\ref{prop:quotient-form}), it suffices that
every nonzero closed ideal of $B$ either admits a tracial state or has a
nonzero quotient containing a nonzero projection.

Corollary~\ref{mainC} contains the criteria for real rank zero, type~I,
residually finite-dimensional and strongly semisimple targets
(Corollary~\ref{cor:classes}). It is strictly stronger than the direct
tracial condition $\Itr(B)=0$ of Theorem~\ref{mainA}
(Proposition~\ref{prop:compare}), and it applies to targets on which the
spectral radius is discontinuous and which have no nonzero idempotents
(Section~\ref{sec:examples}). Three such examples are worth isolating:
the Razak--Jacelon algebra $\cW$~\cite{Jacelon}; an uncountable
$c_0$-direct sum of copies of $\cW$, which has jointly faithful but no
faithful tracial state; and the cone $C_0((0,1],\cO_2\otimes\cK)$, which
has no tracial states and no projections, so that Theorem~\ref{mainA}
is vacuous, but whose quotients contain projections. By
Theorem~\ref{mainB}, a discontinuous dense-range Jordan homomorphism into a
simple $C^*$-algebra $B$ could exist only if $\cS(T)=B$ and $B$ is
projectionless, non-type~I and without tracial states. The stabilization
$\cW\otimes\cK$ is a canonical test case of this kind
(Problem~\ref{prob:WK}).

The characteristic-group point of view of Rosendal and
Suarez~\cite{RosendalSuarez} motivated this work. For a homomorphism of
Polish groups $\pi\colon G\to H$, the \emph{characteristic group} is the
intersection of the closures of the images of identity neighbourhoods; it
is the obstruction to continuity. In Section~\ref{sec:char} we show that,
for Jordan homomorphisms of Banach algebras, the analogous characteristic
set is $\cS(T)\cap Q(B)$, where $Q(B)$ is the quasi-invertible group, and
that for dense-range maps into $C^*$-algebras it is a closed normal
subgroup of $(Q(B),\cp)$ which is a Banach--Lie group in its own right. This description is a reformulation
of classical separating-space theory and we present it as such.

\subsection*{Status of the results}
We separate three kinds of statements.
\begin{itemize}
\item \emph{Classical, due to Civin and Yood~\cite{CivinYood}:} the
separating space of a dense-range Jordan homomorphism is a closed Jordan
ideal~\cite[\S4]{CivinYood}; closed Jordan ideals of $C^*$-algebras are
two-sided ideals~\cite[Theorem~5.3]{CivinYood}; dense-range Jordan maps
into strongly semisimple algebras are continuous~\cite[Theorem~4.6]{CivinYood};
and special cases of the idempotent obstruction~\cite[Lemmas~4.2, 4.4,
4.5]{CivinYood}. Spectral inclusion for Jordan maps is a standard
consequence of the Jacobson--Rickart identity.
\item \emph{Elementary deductions from these:} the general idempotent
obstruction (Lemma~\ref{lem:idem}), the quotient transfer
(Lemma~\ref{lem:transfer}), the characteristic-set formulation of
Section~\ref{sec:char}, the type~I conclusion of Theorem~\ref{mainB}, and
the restrictions of Section~\ref{sec:banach}.
\item \emph{New, to the best of our knowledge:} the tracial annihilation
of the separating space (Theorem~\ref{mainA}), its hereditary extension to
all subquotients (the tracial part of Theorem~\ref{mainB}), the
continuity criterion of Corollary~\ref{mainC} and its comparison with the
direct tracial condition, and the applications in
Section~\ref{sec:examples}, which lie outside all the classical criteria.
Theorem~\ref{mainA} is a short argument from classical ingredients; its
interest lies in its consequences.
\end{itemize}

\subsection*{Organization}
Section~\ref{sec:prelim} collects the basic facts on Jordan separating
spaces. Section~\ref{sec:char} gives the characteristic-set formulation.
Section~\ref{sec:trace} proves Theorem~\ref{mainA} and a Banach-algebra
version. Section~\ref{sec:hered} proves Theorem~\ref{mainB} and
Corollary~\ref{mainC}. Section~\ref{sec:examples} contains the examples.
Section~\ref{sec:banach} records what survives for general Banach-algebra
targets, and Section~\ref{sec:problems} lists open problems.

\section{Preliminaries on Jordan separating spaces}\label{sec:prelim}

All algebras are complex and associative unless said otherwise, and need
not be unital. For a Banach algebra $E$ let $E^\#=E\oplus\bbC\one$ be its
external unitization with $\|(x,\lambda)\|=\|x\|+|\lambda|$; we write
$\sigma_E(x)$ for the spectrum of $x$ in $E^\#$ (so $0\in\sigma_E(x)$ for
$x\in E$) and $r(x)$ for the spectral radius. A \emph{Jordan
homomorphism} is a complex-linear map $T$ with $T(a^2)=T(a)^2$;
equivalently $T(a\jp b)=T(a)\jp T(b)$ with $a\jp b=\frac12(ab+ba)$.
Associative homomorphisms and antihomomorphisms are Jordan homomorphisms.

\begin{lemma}[spectral inclusion]\label{lem:spec}
Let $T\colon A\to B$ be a Jordan homomorphism of Banach algebras. Then
$T^\#(a+\lambda\one)=T(a)+\lambda\one$ is a unital Jordan homomorphism
$A^\#\to B^\#$ that maps invertible elements to invertible elements.
Consequently $\sigma_B(T(a))\subseteq\sigma_A(a)$ and
$r(T(a))\le r(a)\le\|a\|$ for all $a\in A$.
\end{lemma}

\begin{proof}
$T^\#$ is clearly a unital Jordan homomorphism. By the Jacobson--Rickart
identity~\cite{JacobsonRickart}, Jordan homomorphisms between associative
algebras over a field of characteristic $\neq2$ satisfy
\[
T^\#(xyx)=T^\#(x)\,T^\#(y)\,T^\#(x).
\]
If $x\in A^\#$ is invertible with
inverse $y$, then $T^\#(x)\,T^\#(y^2)\,T^\#(x)=T^\#(xy^2x)=\one$, so
$T^\#(x)$ has both a left and a right inverse. Apply this to
$x=\lambda\one-a$ with $\lambda\notin\sigma_A(a)$.
\end{proof}

\begin{proposition}[the Jordan separating space]\label{prop:sep}
Let $T\colon A\to B$ be a Jordan homomorphism of Banach algebras,
$C=\bcl{T(A)}$ and $J=\cS(T)$. Then $C$ is a closed Jordan subalgebra of
$B$, $J$ is a closed Jordan ideal of $C$, the induced map
$A\to C/J$, $a\mapsto T(a)+J$, is continuous, and $J$ is the smallest
closed Jordan ideal of $C$ with this property. In particular $T$ is
continuous if and only if $J=0$. If $T$ has dense range, then $J$ is a
closed Jordan ideal of $B$ and of $B^\#$.
\end{proposition}

\begin{proof}
$J$ is the vertical section over $0$ of the closed linear subspace
$\bcl{\Gamma_T}$ of $A\times B$, hence a closed subspace, and
$\bcl{\Gamma_T}=\{(a,T(a)+j):a\in A,\ j\in J\}$. If $j=\lim T(a_n)$ with
$a_n\to0$, then $T(a)\jp j=\lim T(a\jp a_n)\in J$ for every $a\in A$, and
by density $c\jp j\in J$ for every $c\in C$. The map
$\mathrm{id}\times q\colon A\times C\to A\times C/J$ is open, and the
preimage of the graph of $a\mapsto T(a)+J$ is $\bcl{\Gamma_T}$; hence that
graph is closed and the closed graph theorem gives continuity. If
$A\to C/I$ is continuous, every $j=\lim T(a_n)$ with $a_n\to0$ maps to
$0$ in $C/I$, so $J\subseteq I$. The final sentence follows from $C=B$
and $\one\jp j=j$.
\end{proof}

The next lemma is classical for associative homomorphisms; for Jordan
maps, Civin and Yood proved the special cases of idempotents lying in
$T(A)$, of one-sided identities, and of central idempotents
\cite[Lemmas~4.2, 4.4, 4.5]{CivinYood}. Note that no density is assumed.

\begin{lemma}[idempotent obstruction]\label{lem:idem}
For every Jordan homomorphism $T\colon A\to B$ of Banach algebras,
$\cS(T)$ contains no nonzero idempotent.
\end{lemma}

\begin{proof}
Let $0\ne p=p^2\in\cS(T)$ and choose $a_n\to0$ with $T(a_n)\to p$. Let
$\Gamma=\{z:|z-1|=\tfrac12\}$. Since $\sigma_B(p)\subseteq\{0,1\}$, upper
semicontinuity of the spectrum gives $\Gamma\cap\sigma_B(x)=\emptyset$ for
all $x$ near $p$, and the Riesz idempotent
$E(x)=\frac{1}{2\pi i}\oint_\Gamma(z\one-x)^{-1}\,dz$ depends continuously
on such $x$. As $E(p)=p\ne0$, we get $E(T(a_n))\neq0$ for large $n$, so
$\sigma_B(T(a_n))$ meets $\{|z-1|<\frac12\}$ and $r(T(a_n))\ge\frac12$.
This contradicts $r(T(a_n))\le\|a_n\|\to0$ (Lemma~\ref{lem:spec}).
\end{proof}

\begin{lemma}\label{lem:transfer}
Let $T\colon A\to B$ be a Jordan homomorphism and $\rho\colon B\to D$ a
continuous algebra homomorphism of Banach algebras. Then $\rho\circ T$ is
a Jordan homomorphism and $\rho(\cS(T))\subseteq\cS(\rho\circ T)$. If
$T(A)$ is dense in $B$ and $\rho(B)$ is dense in $D$, then $\rho\circ T$
has dense range.
\end{lemma}

\begin{proof}
If $j=\lim T(a_n)$ with $a_n\to 0$, then $\rho(j)=\lim\rho T(a_n)$. The
rest is clear.
\end{proof}

\begin{theorem}[Civin--Yood {\cite[Theorem~5.3]{CivinYood}}]\label{thm:CY}
Every closed Jordan ideal of a $C^*$-algebra is a two-sided ideal.
\end{theorem}

\begin{corollary}\label{cor:CY}
If $T\colon A\to B$ is a dense-range Jordan homomorphism into a
$C^*$-algebra, then $\cS(T)$ is a closed two-sided self-adjoint ideal of
$B$. Its closed ideals are exactly the closed ideals of $B$ contained in
it.
\end{corollary}

\begin{proof}
Combine Proposition~\ref{prop:sep} with Theorem~\ref{thm:CY}; closed
ideals of $C^*$-algebras are self-adjoint, and a closed ideal of a closed
ideal of a $C^*$-algebra is an ideal of the whole algebra.
\end{proof}

\section{Characteristic sets and groups}\label{sec:char}

For a Banach algebra $E$ put $Q(E)=\{x\in E:\one+x\in\GL(E^\#)\}$ with the
circle product $x\cp y=x+y+xy$; the map $x\mapsto\one+x$ is an
isomorphism of topological groups from $(Q(E),\cp)$ onto
$(\one+E)\cap\GL(E^\#)$. Thus $Q(E)$ is an open subset of $E$ and a
completely metrizable group, Polish when $E$ is separable. By
Lemma~\ref{lem:spec}, a Jordan homomorphism maps $Q(A)$ into $Q(B)$; an
associative homomorphism restricts to a group homomorphism
$Q(A)\to Q(B)$, but a Jordan homomorphism need not (the transpose on
$M_2(\bbC)$ reverses products).

\begin{definition}\label{def:char}
For a Jordan homomorphism $T\colon A\to B$ put
\[
\mathcal N(T)=\bigcap_{\varepsilon>0}\
\bcl{T\bigl(Q(A)\cap\{\|a\|<\varepsilon\}\bigr)}^{\,Q(B)},
\]
the closures being taken in $Q(B)$. When $T$ is associative,
$\mathcal N(T)$ is precisely the characteristic group of
$T|_{Q(A)}\colon Q(A)\to Q(B)$ in the sense of~\cite{RosendalSuarez}.
\end{definition}

\begin{proposition}\label{prop:exact}
For every Jordan homomorphism $T\colon A\to B$,
\[
\mathcal N(T)=\cS(T)\cap Q(B)\qquad\text{and}\qquad
\cS(T)=\spn_{\bbC}\mathcal N(T).
\]

Moreover $\mathcal N(T)$ is relatively open in $\cS(T)$ and relatively
closed in $Q(B)$, and the following are equivalent: (i) $T$ is
continuous; (ii) $\mathcal N(T)=\{0\}$; (iii) $\mathcal N(T)$ is compact.
\end{proposition}

\begin{proof}
If $b\in\mathcal N(T)$, a diagonal choice gives $u_n\to0$ in $Q(A)$ with
$T(u_n)\to b$, so $b\in\cS(T)$. Conversely, if $b\in\cS(T)\cap Q(B)$ and
$a_n\to0$ with $T(a_n)\to b$, then $a_n\in Q(A)$ for large $n$, so $b$ lies
in each closure. For $j\in\cS(T)$ and $0<|t|<\|j\|^{-1}$ we have
$tj\in\cS(T)\cap Q(B)$, giving the span formula. The topological
statements hold since $Q(B)$ is open and $\cS(T)$ closed. For (iii)$\Rightarrow$(i):
$S=\cS(T)$ is a connected Hausdorff space and $\mathcal N(T)$ is a
nonempty open subset of $S$; if it is compact it is also closed in $S$, hence
equals $S$, and the only compact Banach space is $\{0\}$.
\end{proof}

\begin{remark}
The equivalence (i)$\Leftrightarrow$(iii) uses no multiplicative
structure: for any linear map $L$ between Banach spaces and any open
neighbourhood $V$ of $0$, $L$ is continuous if and only if $\cS(L)\cap V$
is compact. For associative $T$ one can also argue with Liouville's
theorem applied to $z\mapsto e^{zb}$, $b\in\cS(T)$.
\end{remark}

\begin{theorem}\label{thm:group}
Suppose that either $T\colon A\to B$ is an associative homomorphism with
dense range into a Banach algebra, or $T$ is a Jordan homomorphism with
dense range into a $C^*$-algebra. Put $J=\cS(T)$. Then $J$ is a closed
two-sided ideal of $B$ and
\begin{enumerate}
\item $\mathcal N(T)=Q(J)$ is a closed normal subgroup of $(Q(B),\cp)$,
namely the kernel of the continuous homomorphism $Q(B)\to Q(B/J)$
induced by the quotient map;
\item $\mathcal N(T)$ is a complex Banach--Lie group in its own right,
modelled on $J$, with Lie algebra $(J,[\cdot,\cdot])$, and its identity
component is generated by $\{\exp(j)-\one: j\in J\}$. The inclusion
$\mathcal N(T)\subseteq Q(B)$ is that of a closed normal subgroup; we do
not claim that it is a split Banach--Lie subgroup, which would require
$J$ to be complemented in $B$, and nothing below uses splitness.
\end{enumerate}

If moreover $B$ is semisimple and $T$ is associative and discontinuous,
then $J$ is infinite-dimensional and $\mathcal N(T)$ is not locally
compact.
\end{theorem}

\begin{proof}
$J$ is an ideal by Proposition~\ref{prop:sep} (associative case) or
Corollary~\ref{cor:CY} (Jordan case). If $j\in J$ and $\one+j$ is
invertible in $B^\#$, then $(\one+j)^{-1}-\one=-j(\one+j)^{-1}\in J$;
hence $Q(J)=J\cap Q(B)=\mathcal N(T)$ by Proposition~\ref{prop:exact}.
The kernel of $Q(B)\to Q(B/J)$ is $J\cap Q(B)$, which gives~(1). The set
$Q(J)$ is open in the Banach space $J$ and the group operations are
analytic; near $0$ the maps $j\mapsto \exp(j)-\one$ and
$x\mapsto\log(\one+x)$ are mutually inverse charts, which gives the Lie
algebra, and a connected topological group is generated by any identity
neighbourhood. For the last statement, $J$ contains no nonzero idempotent
(Lemma~\ref{lem:idem}); a finite-dimensional algebra without nonzero
idempotents is nilpotent, and a nilpotent ideal lies in $\rad(B)=0$. An
open subset of an infinite-dimensional Banach space is not locally
compact.
\end{proof}

\begin{remark}
For associative homomorphisms between \emph{separable} Banach algebras,
Theorem~\ref{thm:group} allows one to apply the finite-covering criteria
of~\cite[\S2]{RosendalSuarez}, which characterize triviality and
compactness of characteristic groups of homomorphisms between Polish
groups, to the restriction $Q(A)\to Q(B)$. Since $T|_{Q(A)}$ is not a group
homomorphism for general Jordan maps, these criteria do not transfer to
the Jordan setting without a separate argument.
\end{remark}

\section{The tracial obstruction}\label{sec:trace}

We first state the argument for general Banach-algebra targets.

\begin{theorem}\label{thm:banach-trace}
Let $T\colon A\to B$ be a dense-range Jordan homomorphism of Banach
algebras, and let $\Phi$ be a family of linear functionals on $B$ such that,
for each $\varphi\in\Phi$, $\varphi(bc)=\varphi(cb)$ for all $b,c\in B$ and
$|\varphi(b)|\le C_\varphi\, r(b)$ for some constant $C_\varphi$. Then
\[
K_\Phi(B)=\{x\in B:\ \varphi(bx)=0\ \text{for all } b\in B,\ \varphi\in\Phi\}
\]
is a closed two-sided ideal of $B$ containing $\cS(T)$, and the induced
map $A\to B/K_\Phi(B)$ is continuous.
\end{theorem}

\begin{proof}
Spectrally bounded functionals are bounded, so $K_\Phi(B)$ is closed. For
$x\in K_\Phi(B)$ and $b,c\in B$ we have $\varphi(c\,bx)=\varphi((cb)x)=0$
and, by traciality, $\varphi(c\,xb)=\varphi(bc\,x)=0$; thus $K_\Phi(B)$ is
a two-sided ideal. By Lemma~\ref{lem:spec},
$|\varphi(T(a))|\le C_\varphi\|a\|$, so $\varphi\circ T$ is continuous
and $\varphi$ vanishes on $J=\cS(T)$. For $j\in J$ and $b\in B$ we have
$b\jp j\in J$ by Proposition~\ref{prop:sep}, so
$0=\varphi(b\jp j)=\frac12(\varphi(bj)+\varphi(jb))=\varphi(bj)$. Hence
$J\subseteq K_\Phi(B)$, and the last assertion follows from
Proposition~\ref{prop:sep}.
\end{proof}

For a $C^*$-algebra $B$ let $\cT(B)$ be the set of tracial states. For
$\tau\in\cT(B)$ let $N_\tau=\{b:\tau(b^*b)=0\}$, and put
$\Itr(B)=\bigcap_{\tau\in\cT(B)}N_\tau$, with $\Itr(B)=B$ if
$\cT(B)=\emptyset$. For tracial $\tau$ one has $N_\tau=\ker\pi_\tau$:
if $x\in N_\tau$, then
$\tau(b^*x^*xb)=\tau(xbb^*x^*)\le\|b\|^2\tau(xx^*)=\|b\|^2\tau(x^*x)=0$,
so $\pi_\tau(x)=0$; conversely, if $\pi_\tau(x)=0$ then
$\tau(e_\lambda x^*xe_\lambda)=0$ for an approximate unit $(e_\lambda)$,
and $\tau(x^*x)=0$ in the limit. In particular $N_\tau$ is a closed
two-sided ideal.

\begin{lemma}\label{lem:trace-spec}
If $B$ is a $C^*$-algebra and $\tau\in\cT(B)$, then $|\tau(b)|\le r(b)$
for every $b\in B$.
\end{lemma}

\begin{proof}
Let $\widetilde B$ be the unitization of $B$ as a $C^*$-algebra (if $B$ is
unital, take $\widetilde B=B\oplus\bbC$); spectra in $\widetilde B$ and in
$B^\#$ coincide. Then $\widetilde\tau(b+\lambda\one)=\tau(b)+\lambda$ is a
tracial state on $\widetilde B$, so for every invertible
$s\in\widetilde B$,
$|\tau(b)|=|\widetilde\tau(sbs^{-1})|\le\|sbs^{-1}\|$. By the spectral
radius formula of Murphy and West~\cite{MurphyWest}, the infimum of the
right-hand side over all invertible $s$ is $r(b)$. (See
also~\cite{MathieuTrace}.)
\end{proof}

\begin{proposition}\label{prop:identify}
For every $C^*$-algebra $B$, $K_{\cT(B)}(B)=\Itr(B)$.
\end{proposition}

\begin{proof}
By Lemma~\ref{lem:trace-spec}, $\Phi=\cT(B)$ satisfies the hypotheses of
Theorem~\ref{thm:banach-trace}. Fix $\tau\in\cT(B)$. If $\tau(bx)=0$ for
all $b$, take $b=x^*$ to get $x\in N_\tau$. Conversely, if $x\in N_\tau$,
then $|\tau(bx)|^2\le\tau(bb^*)\tau(x^*x)=0$ for every $b$. Intersect over
$\tau$.
\end{proof}

\begin{theorem}\label{thm:A}
Let $T\colon A\to B$ be a dense-range Jordan homomorphism from a Banach
algebra into a $C^*$-algebra. Then $\cS(T)\subseteq\Itr(B)$. Equivalently,
for every $\tau\in\cT(B)$, every $j\in\cS(T)$ and every $b\in B$,
\[
\tau(j)=\tau(bj)=\tau(jb)=\tau(j^*j)=0 .
\]
\end{theorem}

\begin{proof}
This is Theorem~\ref{thm:banach-trace} combined with
Proposition~\ref{prop:identify}. Directly: $\tau\circ T$ is continuous by
Lemmas~\ref{lem:spec} and~\ref{lem:trace-spec}, so $\tau$ vanishes on
$J=\cS(T)$; since $J$ is a Jordan ideal of $B$, $j^*\jp j\in J$ and
$0=\tau(j^*\jp j)=\tau(j^*j)$.
\end{proof}

\begin{corollary}\label{cor:faithful}
Let $B$ be a $C^*$-algebra.
\begin{enumerate}
\item The map $A\to B/\Itr(B)$, $a\mapsto T(a)+\Itr(B)$, is continuous for
every dense-range Jordan homomorphism $T\colon A\to B$.
\item If the tracial states of $B$ are jointly faithful, i.e.
$\Itr(B)=0$, every dense-range Jordan homomorphism into $B$ is continuous.
This applies in particular when $B$ has a faithful tracial state, and
when $B$ is simple and has at least one tracial state.
\end{enumerate}
\end{corollary}

\begin{proof}
(1) follows from Theorem~\ref{thm:A} and Proposition~\ref{prop:sep}, and
(2) is the case $\Itr(B)=0$. A tracial state on a simple $C^*$-algebra is
faithful, as $N_\tau$ is a proper closed ideal.
\end{proof}

\begin{example}[dense range cannot be omitted]\label{ex:density}
Let $X$ be an infinite-dimensional Banach space with zero product, $f$ a
discontinuous linear functional on $X$, and $A=X^\#$. Then
$T(\lambda\one+x)=\lambda I_2+f(x)e_{12}$ is a unital discontinuous
homomorphism $A\to M_2(\bbC)$ with $\cS(T)=\bbC e_{12}$. The trace
$\tau=\frac12\mathrm{Tr}$ is faithful, but $\tau(e_{12}^*e_{12})=\frac12$.
The range $\bbC I_2+\bbC e_{12}$ is not dense, and $\cS(T)$ is not a
Jordan ideal of $M_2(\bbC)$.
\end{example}

\section{The hereditary obstruction}\label{sec:hered}

A \emph{subquotient} of a $C^*$-algebra $J$ is a $C^*$-algebra $L/K$ where
$K\subseteq L$ are closed ideals of $J$. We call a $C^*$-algebra $D$ of
\emph{type~I} if $\pi(D)\supseteq\cK(H_\pi)$ for every irreducible
representation $\pi$ of $D$; by the theorems of Glimm and Sakai this agrees
with the other usual definitions~\cite{Dixmier}. Closed ideals and quotients
of type~I algebras are of type~I.

\begin{lemma}\label{lem:typeI}
Every nonzero $C^*$-algebra $M$ of type~I has a nonzero quotient that
contains a nonzero projection.
\end{lemma}

\begin{proof}
Let $\pi$ be an irreducible representation of $M$ on $H$. Then
$\pi(M)\cong M/\ker\pi$ contains $\cK(H)$, hence a rank-one projection.
\end{proof}

\begin{lemma}\label{lem:trace-ext}
Let $L$ be a closed ideal of a $C^*$-algebra $D$ and $\sigma$ a tracial
state on $L$. Then the unique state $\widetilde\sigma$ of $D$ extending
$\sigma$ is tracial.
\end{lemma}

\begin{proof}
Existence and uniqueness of $\widetilde\sigma$ are standard
\cite[Theorem~3.3.9]{MurphyBook}; we regard it as a state on the
unitization of $D$. Let $(e_\lambda)$ be an approximate unit of $L$, so
$\sigma(e_\lambda)\to1$. For $d\in D$, the Cauchy--Schwarz inequality and
$(\one-e_\lambda)^2\le\one-e_\lambda$ give
\[
|\widetilde\sigma(d)-\widetilde\sigma(e_\lambda de_\lambda)|
\le|\widetilde\sigma((\one-e_\lambda)d)|+|\widetilde\sigma(e_\lambda d(\one-e_\lambda))|
\le 2\|d\|\,(1-\sigma(e_\lambda))^{1/2}\to0 .
\]
Hence, using $de_\lambda\in L$ and traciality of $\sigma$,
\[
\widetilde\sigma(d^*d)=\lim\sigma\bigl((de_\lambda)^*(de_\lambda)\bigr)
=\lim\sigma\bigl((de_\lambda)(de_\lambda)^*\bigr)
=\lim\widetilde\sigma(de_\lambda^2d^*)\le\widetilde\sigma(dd^*),
\]
because $de_\lambda^2d^*\le dd^*$. Replacing $d$ by $d^*$ gives equality.
A positive functional with $\widetilde\sigma(d^*d)=\widetilde\sigma(dd^*)$
for all $d$ is tracial, by polarization.
\end{proof}

\begin{theorem}\label{thm:B}
Let $T\colon A\to B$ be a dense-range Jordan homomorphism from a Banach
algebra into a $C^*$-algebra, and $J=\cS(T)$. Let $K\subsetneq L\subseteq
J$ be closed ideals of $B$ and $M=L/K$. Then
\begin{enumerate}
\item $M$ contains no nonzero projection; in particular, $M$ is not
unital;
\item $M$ admits no tracial state.
\end{enumerate}
Equivalently, no nonzero subquotient of $J$ belongs to the class $\cP$
of nonzero $C^*$-algebras that contain a nonzero projection or admit a
tracial state. Consequently,
\begin{enumerate}[resume]
\item $M$ is not of type~I; in particular, every quotient of $J$ is
antiliminal.
\end{enumerate}
\end{theorem}

\begin{proof}
Let $q\colon B\to D=B/K$ be the quotient map. By Lemma~\ref{lem:transfer},
$qT$ is a dense-range Jordan homomorphism into the $C^*$-algebra $D$, and
$M\subseteq q(J)\subseteq\cS(qT)$. Moreover $M$ is a nonzero closed ideal
of $D$.

(1) A nonzero projection in $M$ is a nonzero idempotent in $\cS(qT)$,
contradicting Lemma~\ref{lem:idem}.

(2) Let $\sigma$ be a tracial state on $M$. By Lemma~\ref{lem:trace-ext}
it extends to a tracial state $\widetilde\sigma$ on $D$. By
Theorem~\ref{thm:A} applied to $qT$, $M\subseteq\cS(qT)\subseteq
N_{\widetilde\sigma}$, so $\sigma(x^*x)=0$ for all $x\in M$, i.e.
$\sigma=0$, a contradiction.

(3) If $M$ were of type~I, Lemma~\ref{lem:typeI} would give a closed
ideal $K'$ of $M$ with $M/K'$ nonzero and containing a nonzero
projection. Writing $K'=K''/K$ with $K\subseteq K''\subsetneq L$ closed
ideals of $B$, we have $M/K'\cong L/K''$, a nonzero subquotient of $J$
containing a projection, contrary to~(1).
\end{proof}

\begin{remark}
Part~(3) can also be proved directly: an irreducible representation of
$M$ extends to an irreducible representation $\pi$ of $D$
\cite[Theorem~5.5.1]{MurphyBook}, $\pi(M)$ contains a rank-one projection,
and this projection lies in $\cS(\pi qT)$ by Lemma~\ref{lem:transfer},
contradicting Lemma~\ref{lem:idem}. Either way, the type~I conclusion is
a consequence of the hereditary projection obstruction, not a third
independent principle. Only the tracial part~(2) uses
Theorem~\ref{mainA}.
\end{remark}

\begin{remark}[single algebras versus subquotients]
For a \emph{single} $C^*$-algebra, being projectionless, being without
tracial states and being non-type~I are independent properties:
$\cW$ is projectionless and non-type~I but has a tracial state;
$\cO_2\otimes\cK$ is non-type~I and has no tracial states but contains
projections; and
\[
D_0=C_0\bigl((0,1),\cK(\ell^2)\bigr)
\]
is of type~I yet projectionless (a continuous projection-valued function
on $(0,1)$ vanishing at both ends is zero) and without tracial states (a
bounded trace on $D_0$ restricts, for each $0\le f\in C_0((0,1))$, to
the bounded positive trace $y\mapsto\tau(f\otimes y)$ on $\cK(\ell^2)$;
on each corner $M_n(\bbC)$ it is a multiple $c\,\mathrm{Tr}$ with $c$
independent of $n$, and boundedness on the projections of rank $n$
forces $c=0$). The algebra $D_0$ shows why Theorem~\ref{thm:B} must be
read hereditarily: $D_0$ itself lies outside $\cP$, but the evaluation
quotients $D_0\to\cK(\ell^2)$ contain projections. This is  the
mechanism of Lemma~\ref{lem:typeI}.
\end{remark}

\begin{corollary}\label{cor:C}
Let $B$ be a $C^*$-algebra in which every nonzero closed ideal has a
nonzero subquotient belonging to $\cP$. Then every dense-range Jordan
homomorphism from a Banach algebra into $B$ is continuous.
\end{corollary}

\begin{proof}
If $T$ were discontinuous, $J=\cS(T)$ would be a nonzero closed ideal of
$B$ (Corollary~\ref{cor:CY}), so it would have a nonzero subquotient in
$\cP$, contrary to Theorem~\ref{thm:B}.
\end{proof}

The hypothesis of Corollary~\ref{cor:C} can be stated without
subquotients, which makes it easier to check in practice.

\begin{proposition}\label{prop:quotient-form}
For a nonzero closed ideal $I$ of a $C^*$-algebra, the following are
equivalent:
\begin{enumerate}[label=\textup{(\roman*)}]
\item $I$ has a nonzero subquotient in $\cP$;
\item $I$ admits a tracial state, or $I$ has a nonzero quotient
containing a nonzero projection.
\end{enumerate}
Consequently, if every nonzero closed ideal of $B$ either admits a
tracial state or has a nonzero quotient containing a nonzero projection,
then every dense-range Jordan homomorphism from a Banach algebra into
$B$ is continuous.
\end{proposition}

\begin{proof}
(ii)$\Rightarrow$(i) is clear, since $I=I/0$ and quotients of $I$ are
subquotients. For (i)$\Rightarrow$(ii), let $K\subsetneq L\subseteq I$ be
closed ideals with $L/K\in\cP$. If $L/K$ contains a nonzero projection,
so does the quotient $I/K\supseteq L/K$. If $L/K$ admits a tracial state,
then, as $L/K$ is a closed ideal of $I/K$, Lemma~\ref{lem:trace-ext}
extends it to a tracial state of $I/K$, and composing with $I\to I/K$
gives a tracial state of $I$. The last assertion is
Corollary~\ref{cor:C}.
\end{proof}

\begin{corollary}\label{cor:classes}
Every dense-range Jordan homomorphism from a Banach algebra into a
$C^*$-algebra $B$ is continuous in each of the following cases:
\begin{enumerate}
\item $B$ has real rank zero;
\item $B$ is of type~I;
\item $\Itr(B)=0$;
\item $B$ is residually finite-dimensional;
\item $B$ is strongly semisimple, i.e. the intersection $\srad(B)$ of its
maximal modular ideals is $0$;
\item there is a family of surjective $*$-homomorphisms
$\rho_i\colon B\to B_i$ with $\bigcap_i\ker\rho_i=0$ such that every
nonzero closed ideal of every $B_i$ has a nonzero subquotient in $\cP$;
for instance, each $B_i$ is of type~I, or is a simple $C^*$-algebra
containing a nonzero projection or admitting a tracial state.
\end{enumerate}
\end{corollary}

\begin{proof}
Let $L\ne0$ be a closed ideal of $B$; we exhibit a nonzero subquotient of
$L$ in $\cP$.
(1) $L$ is hereditary, so it contains a nonzero projection by
\cite{BrownPedersen}.
(2) $L$ is of type~I, so it has a quotient in $\cP$ by
Lemma~\ref{lem:typeI}.
(3) Some $\tau\in\cT(B)$ satisfies $\tau|_L\neq0$; then
$\|\tau|_L\|^{-1}\tau|_L$ is a tracial state on $L$.
(4) Some irreducible finite-dimensional representation $\pi$, with
$\pi(B)=M_n(\bbC)$, satisfies $\pi(L)\neq0$; then
$L/(L\cap\ker\pi)\cong\pi(L)=M_n(\bbC)$.
(5) Some maximal modular ideal $N$, which is closed, does not contain $L$;
then $L+N=B$ and $L/(L\cap N)\cong B/N$ is unital.
(6) Some $\rho_i$ satisfies $\rho_i(L)\neq0$; then
$L/(L\cap\ker\rho_i)\cong\rho_i(L)$ is a nonzero closed ideal of $B_i$,
and a subquotient of it in $\cP$ is a subquotient of $L$ (type~I ideals
are handled by Lemma~\ref{lem:typeI}). Now apply Corollary~\ref{cor:C}.
\end{proof}

\begin{remark}
Several of the cases in Corollary~\ref{cor:classes} can be obtained
separately: (5) is~\cite[Theorem~4.6]{CivinYood} specialized to
$C^*$-algebras, (3) is Corollary~\ref{cor:faithful}, and (1), (2), (4) and
(6) follow from Lemma~\ref{lem:idem} by known arguments. The point of
Corollary~\ref{cor:C} is that projections and tracial states can be
mixed inside one target, and that it is the subquotients of ideals of
$B$, rather than $B$ itself, that must be tested.
\end{remark}

The improvement over the direct tracial criterion can be made precise.

\begin{proposition}\label{prop:compare}
For a $C^*$-algebra $B$ consider the conditions
\begin{enumerate}[label=\textup{(\alph*)}]
\item $\Itr(B)=0$;
\item every nonzero closed ideal of $B$ admits a tracial state;
\item every nonzero closed ideal of $B$ has a nonzero subquotient in
$\cP$.
\end{enumerate}

Then \textup{(a)}$\Leftrightarrow$\textup{(b)}$\Rightarrow$\textup{(c)},
and \textup{(c)}$\not\Rightarrow$\textup{(a)}. Each of \textup{(a)} and
\textup{(c)} implies continuity of every dense-range Jordan homomorphism
into $B$.
\end{proposition}

\begin{proof}
(a)$\Rightarrow$(b) is Corollary~\ref{cor:classes}(3). For
(b)$\Rightarrow$(a), apply~(b) to $L=\Itr(B)$: a tracial state on $L$
extends to a tracial state $\widetilde\sigma$ of $B$
(Lemma~\ref{lem:trace-ext}) that is nonzero on $L_+$, whereas
$L\subseteq N_{\widetilde\sigma}$ forces $\widetilde\sigma|_{L_+}=0$; so
$L=0$. (b)$\Rightarrow$(c) is trivial. The cone of
Example~\ref{ex:cone} satisfies~(c) but has no tracial states, so
$\Itr(B)=B\neq0$. The last sentence is Corollaries~\ref{cor:faithful}
and~\ref{cor:C}.
\end{proof}

\section{Examples}\label{sec:examples}

The following targets are not covered by strong semisimplicity, real rank
zero or ideals rich in idempotents, type~I structure, residual
finite-dimensionality, or continuity of the spectral radius (which on a
$C^*$-algebra holds  for type~I algebras~\cite{Shulman}).

\begin{example}\label{ex:W}
Jacelon's algebra $\cW$~\cite{Jacelon} is a simple, separable, nuclear,
nonunital, stably projectionless $C^*$-algebra with a unique tracial state.
By Corollary~\ref{cor:faithful}, every dense-range Jordan homomorphism from
a Banach algebra into $\cW$ is continuous. Here $\cW$ has no nonzero
idempotents (an idempotent in a $C^*$-algebra is similar to a projection);
it has no maximal modular ideals, so $\srad(\cW)=\cW$; and, being
simple, nonzero and projectionless, it is not of type~I by
Lemma~\ref{lem:typeI} (a nonzero quotient of $\cW$ is $\cW$ itself).
Consequently its spectral radius is discontinuous by Shulman's
characterization~\cite{Shulman}. The continuity conclusion applies to
every simple $C^*$-algebra with a tracial state.
\end{example}

\begin{example}\label{ex:Wsum}
Let $I$ be uncountable and $B=c_0\text{-}\bigoplus_{i\in I}\cW$. The states
$\tau_i=\tau_{\cW}\circ\mathrm{pr}_i$ are tracial and jointly faithful, so
$\Itr(B)=0$ and Corollary~\ref{cor:faithful} applies. However, $B$ has no
faithful state: if $0\ne h\in\cW_+$ has norm at most $1$ and $h_i$ denotes
its copy in the $i$-th summand, then for every state $\rho$ and every finite
$F\subseteq I$ we have $\sum_{i\in F}\rho(h_i)=\rho(\sum_{i\in F}h_i)\le1$,
so $\rho(h_i)=0$ for all but countably many $i$. The algebra $B$ is
non-separable, projectionless and non-type~I.
\end{example}

\begin{example}[a traceless projectionless target]\label{ex:cone}
Let $D=\cO_2\otimes\cK$ and $B=C_0((0,1],D)$. Then:
\begin{enumerate}
\item $B$ has no nonzero projections, since a projection-valued continuous
function on $(0,1]$ tending to $0$ at $0$ vanishes identically;
\item $B$ has no tracial states. First, $D$ has no nonzero bounded
positive trace: $D$ is the closure of the increasing union of the unital
corners $\cO_2\otimes M_n(\bbC)\cong M_n(\cO_2)$, and a positive trace
$\varphi$ on $M_n(\cO_2)$ vanishes, because $x\mapsto\varphi(x\otimes
e_{11})$ is a positive trace on $\cO_2$, hence zero~\cite{Cuntz}, and
traciality inside $M_n(\cO_2)$ gives $\varphi(x\otimes e_{ij})=
\varphi\bigl((\one\otimes e_{1j})(x\otimes e_{i1})\bigr)=\delta_{ij}\,
\varphi(x\otimes e_{11})=0$. Now if $\tau$ is a bounded positive trace on
$B$ and $0\le f\in C_0((0,1])$, then $y\mapsto\tau(f\otimes y)$ is a
bounded positive trace on $D$, hence zero; as the tensors $f\otimes y$
span a dense subspace of $B$, $\tau=0$;
\item $B$ has no unital simple quotient: since $D$ is simple, the closed
ideals of $B$ are the $C_0(U,D)$ with $U\subseteq(0,1]$ open, so
the maximal ideals are the kernels of the evaluations $\mathrm{ev}_t$,
$t\in(0,1]$, with quotient $D$; hence $\srad(B)=B$;
\item $B$ is not of type~I and has no finite-dimensional representations.
Indeed, $B$ has the quotient $D$, and $D$ is not of type~I: otherwise its
hereditary subalgebra $\cO_2\otimes e_{11}\cong\cO_2$ would be of type~I
\cite{Dixmier}, and a unital simple type~I algebra $E$ is
finite-dimensional. Indeed, for an irreducible representation $\pi$ of
$E$ on $H_\pi$, the compact operators $\cK(H_\pi)$ form a nonzero closed
ideal of $\pi(E)$; since $\pi(E)\cong E$ is simple, $\pi(E)=\cK(H_\pi)$,
and since $\pi(E)$ is unital, $\dim H_\pi<\infty$. Finite-dimensional
irreducible representations of $B$ would factor through a simple
quotient, which is $D$, and $D$ is simple and infinite-dimensional.
\end{enumerate}
Thus Theorem~\ref{thm:A} is vacuous and none of the criteria listed at the
beginning of this section applies. Nevertheless, the evaluations
$\mathrm{ev}_t\colon B\to D$ are surjective and jointly faithful, and $D$
is simple and contains a nonzero projection, so
Corollary~\ref{cor:classes}(6) shows that every dense-range Jordan
homomorphism into $B$ is continuous.
\end{example}

\begin{example}[mixing the obstructions]\label{ex:mixed}
Let $B=\cW\oplus C_0((0,1],\cO_2\otimes\cK)$. Then $B$ is projectionless,
non-type~I, not strongly semisimple, and $\Itr(B)=0\oplus
C_0((0,1],\cO_2\otimes\cK)\ne0$. Every nonzero closed ideal $L=L_1\oplus L_2$
of $B$ either has $L_2\ne0$, and then a quotient $\cO_2\otimes\cK$ with a
projection, or $L=\cW\oplus0$, which has a tracial state. Corollary~\ref{cor:C}
gives continuity of every dense-range Jordan homomorphism into $B$; neither
the tracial nor the projection mechanism suffices on its own.
\end{example}

\begin{table}[ht]
\centering
\footnotesize
\begin{tabular}{@{}lcccc@{}}
\toprule
 & $\cW$ & $c_0(I,\cW)$ & $\mathcal C$ & $\cW\oplus\mathcal C$\\
\midrule
idempotents in every nonzero ideal & no & no & no & no\\
type~I / continuous spectral radius & no & no & no & no\\
strongly semisimple & no & no & no & no\\
residually finite-dimensional & no & no & no & no\\
faithful tracial state & yes & no & no & no\\
$\Itr(B)=0$ (Theorem~\ref{mainA}) & yes & yes & no & no\\
Corollary~\ref{mainC} applies & yes & yes & yes & yes\\
\bottomrule
\end{tabular}
\caption{Which continuity criteria apply to the examples of
Section~\ref{sec:examples}; here $I$ is uncountable and
$\mathcal C=C_0((0,1],\cO_2\otimes\cK)$.}
\end{table}

\section{General Banach-algebra targets}\label{sec:banach}

For targets that are not $C^*$-algebras, the following restrictions
remain; Theorem~\ref{thm:banach-trace} is the tracial one.

\begin{proposition}\label{prop:banach}
Let $T\colon A\to B$ be a dense-range Jordan homomorphism of Banach
algebras and $J=\cS(T)$.
\begin{enumerate}
\item $J\subseteq\srad(B)$; in particular $T$ is continuous if $B$ is
strongly semisimple~\cite[Theorem~4.6]{CivinYood}.
\item For every $j\in J$, $\sigma_B(j)$ is connected and contains $0$.
\item If $\pi\colon B^\#\to\mathcal B(X)$ is a continuous unital
representation on a nonzero Banach space, then $\pi(J)\cap\bbC I_X=\{0\}$.
\item If $B$ is semiprime and every nonzero closed two-sided ideal of $B$
contains a nonzero idempotent, then $T$ is continuous.
\end{enumerate}
\end{proposition}

\begin{proof}
(1) If $N$ is a maximal modular ideal, $B/N$ is a simple unital algebra,
whose Jordan ideals are trivial by Herstein's theorem~\cite{Herstein55}.
So $\cS(q_NT)$ is $0$ or $B/N$, and the latter contains the unit,
contradicting Lemma~\ref{lem:idem}. Hence $q_N(J)\subseteq\cS(q_NT)=0$
by Lemma~\ref{lem:transfer}.

(2) If $\sigma_B(j)$ had a nonempty clopen part $\Omega$ with
$0\notin\Omega$, let $f$ be holomorphic near $\sigma_B(j)$, equal to $1$
near $\Omega$ and $0$ elsewhere, and write $f(z)=zh(z)$. The Riesz
idempotent $p=f(j)=j\jp h(j)$ is nonzero and lies in $J$, since $J$ is a
Jordan ideal of $B^\#$ (Proposition~\ref{prop:sep}). This contradicts
Lemma~\ref{lem:idem}.

(3) If $\pi(j)=\lambda I_X$ with $\lambda\ne0$ and $a_n\to0$,
$T(a_n)\to j$, then $\pi T(a_n)\to\lambda I_X$, so
$r(\pi T(a_n))\ge|\lambda|/2$ for large $n$, whereas
$r(\pi T(a_n))\le r(T(a_n))\le\|a_n\|\to0$.

(4) If $J\ne0$, Civin and Yood's version of a lemma of Herstein
\cite[Lemma~2.4]{CivinYood} gives a nonzero two-sided ideal $I\subseteq J$;
its closure is a nonzero closed ideal contained in $J$ and therefore
contains a nonzero idempotent, contradicting Lemma~\ref{lem:idem}.
\end{proof}

\begin{remark}[realizable separating ideals]
For an associative dense-range $T$ into a semisimple Banach algebra $B$,
the ideal $J=\cS(T)$ is recovered from the group $\mathcal N(T)$ as
$J=\spn\mathcal N(T)$, and must satisfy, besides
Proposition~\ref{prop:banach}, $J\cap Z(B)=0$ and $\pi(J)=0$ for every
continuous irreducible finite-dimensional representation $\pi$ of $B$;
if $J\ne0$ it is infinite-dimensional (Theorem~\ref{thm:group}). A nonzero
ideal satisfying all these conditions would not by itself produce a
discontinuous homomorphism; for $C^*$-algebra targets,
Theorem~\ref{thm:B} gives much stronger restrictions.
\end{remark}

\section{Open problems}\label{sec:problems}

By Theorem~\ref{thm:B}, if $B$ is simple and $T\colon A\to B$ is a
discontinuous dense-range Jordan homomorphism, then $\cS(T)=B$, and $B$ is
nonunital, projectionless and without tracial states (hence also
non-type~I).

\begin{problem}\label{prob:WK}
Is every dense-range homomorphism (or Jordan homomorphism) from a Banach
algebra into $\cW\otimes\cK$ continuous? We regard this algebra as a
particularly natural test case. It is simple, stably
projectionless and non-type~I, and it has a densely defined lower
semicontinuous trace but no tracial state, so none of the results above
applies.
\end{problem}

\begin{problem}\label{prob:dd}
Let $\tau$ be a densely defined lower semicontinuous trace on a
$C^*$-algebra $B$ and $T\colon A\to B$ a dense-range Jordan homomorphism.
Must $\tau(x^*x)=0$ for every $x$ in $\cS(T)$ with $x^*x$ in the domain of
$\tau$? A positive answer would settle Problem~\ref{prob:WK}. Indeed,
if $T$ were a discontinuous dense-range Jordan homomorphism into
$B=\cW\otimes\cK$, then $\cS(T)=B$ by simplicity. The Pedersen ideal of
$B$ contains a nonzero positive element $a$, and the densely defined trace
$\tau=\tau_{\cW}\otimes\mathrm{Tr}$ is faithful on it, so
$0<\tau(a)<\infty$. With $x=a^{1/2}\in\cS(T)$ we have $x^*x=a$ in the
domain of $\tau$ and $\tau(x^*x)>0$, contradicting a positive answer. The proof of
Theorem~\ref{thm:A} does not extend: an unbounded trace is not a bounded
functional on $B$, $\tau\circ T$ is not defined on all of $A$, and the
spectral bound of Lemma~\ref{lem:trace-spec} has no analogue. A new
argument would be needed. For recent work on traces defined on the
Pedersen ideal, which may provide the right framework, see Gabe and
Miller~\cite{GabeMiller}.
\end{problem}

\begin{problem}
Find intrinsic necessary and sufficient conditions on a closed ideal $J$
of a $C^*$-algebra $B$ for $J=\cS(T)$ for some dense-range (Jordan)
homomorphism $T$. By Theorem~\ref{thm:B}, such a $J\ne0$ must be a
$C^*$-algebra no nonzero subquotient of which contains a projection or
admits a tracial state.
\end{problem}
\section*{Data Availability Statement}
Data sharing is not applicable to this article as no data-sets were generated
or analyzed during the current study.

\section*{Funding}
No funding was received for this manuscript.

\section*{Conflicts of Interest}
The author declare no conflicts of interest.

\section*{Use of Generative-AI Tools Declaration}
The author declares that he has not used Artificial Intelligence (AI)
tools in the creation of this article.

\end{document}